\pdfoutput=1
\documentclass[11pt,reqno]{amsart}
\usepackage[T1]{fontenc}
\usepackage{lmodern,amsmath,amssymb,mathtools,microtype}
\usepackage[letterpaper,hmargin=1.07in,vmargin=1.1in]{geometry}
\usepackage{xcolor}
\definecolor{ink}{RGB}{19,67,108}
\usepackage[colorlinks,linkcolor=ink,citecolor=ink,urlcolor=ink]{hyperref}
\hypersetup{pdftitle={Sharp moment comparisons for Gaussian chaoses},pdfauthor={Alin Galatan}}
\allowdisplaybreaks[1]
\newtheorem{theorem}{Theorem}[section]
\newtheorem{lemma}[theorem]{Lemma}
\newtheorem{proposition}[theorem]{Proposition}
\newtheorem{corollary}[theorem]{Corollary}
\theoremstyle{remark}
\newtheorem{remark}[theorem]{Remark}
\numberwithin{equation}{section}
\newcommand{\E}{\mathbb E}
\newcommand{\R}{\mathbb R}
\newcommand{\C}{\mathbb C}
\newcommand{\N}{\mathbb N}
\newcommand{\ii}{\mathrm i}
\newcommand{\dd}{\,\mathrm d}
\newcommand{\HH}{\mathcal H}
\newcommand{\He}{\mathrm{He}}
\newcommand{\one}{\mathbf 1}
\newcommand{\gap}{D_F}
\newcommand{\code}[1]{\texttt{\small\detokenize{#1}}}
\newcommand{\leanrevision}{29fb43b22ecaecafcccc784c5c8f5f2edd2b3bd3}
\newcommand{\leanrevisionshort}{29fb43b22}
\DeclareMathOperator{\tr}{tr}
\title[Sharp moment comparisons for Gaussian chaoses]{Sharp moment comparisons for Gaussian chaoses}
\author{Alin Galatan}
\email{alin.galatan@gmail.com}
\date{December 2026}

\begin{document}
\begin{abstract}
Let $F$ belong to a real homogeneous Wiener chaos of order $d\ge1$.
We prove
that $\E|F|\le\sqrt{2/\pi}\,\|F\|_2$, with strict inequality when
$d\ge2$ and $F\ne0$. This
follows from a stronger comparison with a standard normal variable $G$:
if $\E F^2=1$, then $\E(|F|-b)_+^2\ge\E(|G|-b)_+^2$ at every threshold
$b>0$, and consequently $\|F\|_p\le\|G\|_p$ for $1\le p<2$ and
$\|F\|_p\ge\|G\|_p$ for $p>2$. The Gaussian value is approached in
every order, so for $1\le p<2$ it is the supremum of $\|F\|_p/\|F\|_2$
on the chaos, and for $d\ge2$ no element attains it. This answers a
question of Janson for $1\le p<2$:
for $d\ge2$, Wick powers are not maximizers.
The proof adds an independent imaginary Gaussian to $F$ and deforms the
inputs through a one-parameter family of complex Gaussian laws. Along
this deformation a functional of the resulting complex polynomial is
monotone for a suitable class of tests. Its derivative is the negative
of an expected weighted square, and its endpoints give the comparison.
We also prove the corresponding comparisons for vectors and for complex chaoses, among
them $\E|Q|\le(\sqrt\pi/2)\,\|Q\|_2$ for a complex chaos $Q$. An
accompanying Lean~4 package proves the comparisons, including strictness
on the closed chaos of countably many inputs.
\end{abstract}
\maketitle

\section{Introduction}\label{sec:intro}

\subsection{The main results}
Let $X_1,X_2,\ldots$ be independent standard real Gaussian variables.
For $d\ge1$ let $\HH_d$ be the Wiener chaos of order $d$, the closed
real linear span in $L^2$ of the products $\prod_i\He_{\alpha_i}(X_i)$ with
$\sum_i\alpha_i=d$, where $\He_k$ is the monic Hermite polynomial of
degree $k$, orthogonal under the standard normal law. Write
$\|F\|_p=(\E|F|^p)^{1/p}$, let $G$ be a standard
real normal variable, and put $c=\E|G|=\sqrt{2/\pi}$.

\begin{theorem}\label{th:l1}
Let $d\ge1$ and $F\in\HH_d$. Then
\begin{equation}\label{eq:l1}
 \E|F|\ \le\ \sqrt{2/\pi}\;\|F\|_2 .
\end{equation}
If $d\ge2$ and $F\ne0$, the inequality is strict.
\end{theorem}

For $d=1$ every $F$ is centered Gaussian and \eqref{eq:l1} is an
equality. Indeed, finite linear combinations of the $X_i$ converging
to $F$ in $L^2$ have variances tending to $\E F^2$, so their laws
converge to the centered Gaussian law with that variance.
The constant cannot be improved in any order
(Theorem~\ref{th:main}(iv)). So the supremum of $\|F\|_1/\|F\|_2$ over
$\HH_d\setminus\{0\}$ equals $\sqrt{2/\pi}$ for every $d$, and for
$d\ge2$ no element of $\HH_d$ attains it. In
particular a Wick power $\He_d(X_1)$ does not maximize $\|F\|_1/\|F\|_2$
on $\HH_d$ when $d\ge2$. This answers, at $p=1$, a question of
Janson~\cite[Remark~7.37]{Janson}, discussed in
Section~\ref{sec:extremal}.

Theorem~\ref{th:l1} is the case $p=1$ of a comparison between $F$ and
$G$ at every threshold. Write $x_+=\max(x,0)$.

\begin{theorem}\label{th:main}
Let $d\ge1$ and let $F\in\HH_d$ satisfy $\E F^2=1$.
\begin{enumerate}
\item[(i)] For every threshold $b>0$,
\begin{equation}\label{eq:excess}
 \gap(b):=\E(|F|-b)_+^2-\E(|G|-b)_+^2\ \ge 0 .
\end{equation}
\item[(ii)] For every finite real $p\ge1$,
\begin{equation}\label{eq:moments}
 \begin{aligned}
 \|F\|_p&\le\|G\|_p &&(1\le p<2),\\
 \|F\|_p&\ge\|G\|_p &&(2<p<\infty).
 \end{aligned}
\end{equation}
\item[(iii)] If $d\ge2$, every inequality in \eqref{eq:excess} and
\eqref{eq:moments} is strict.
If $d=1$, every one is an equality.
\item[(iv)] The inequalities are sharp in each order: for fixed $d$
there are $F_n\in\HH_d$ with $\E F_n^2=1$ such that
$\|F_n\|_p\to\|G\|_p$ for every finite $p\ge1$ and
$D_{F_n}(b)\to0$ for every $b>0$.
\end{enumerate}
\end{theorem}

At $p=2$ both norms equal one. Theorem~\ref{th:l1} is part (ii) at
$p=1$ after scaling, with strictness from part (iii). The moment
comparisons for $p\ne1$ follow from part (i) by integrating in $b$
(Section~\ref{sec:deductions}). The case $p=1$ is a boundary case: as
$b\downarrow0$,
\begin{equation}\label{eq:slope}
 \gap(0)=0,\qquad \gap'(0+)=2(c-\E|F|),
\end{equation}
so part (i) gives $\E|F|\le c$, but it does not give the strict
inequality. We prove strictness at $p=1$ from an exact formula for
$\gap(b)/b$ that remains valid at $b=0$.

\begin{remark}
Part (i) compares integrated tails and not the tails themselves. Indeed
$\E(|F|-b)_+^2=\int_b^\infty2(t-b)\Pr(|F|>t)\dd t$, and an ordering of
the tail probabilities at every threshold would force $|F|$ and $|G|$
to have the same law, because their second moments agree.
\end{remark}

\subsection{The idea of the proof: a monotone functional}
Let $F\in\HH_d$ be a polynomial in $X_1,\ldots,X_n$ with $\E F^2=1$, and
put $\Gamma=\sum_{i=1}^n(\partial_iF)^2$. Gaussian integration by parts
gives, for smooth $\psi$ of moderate growth,
\[
 d\,\E[F\psi(F)]=\E[\Gamma\psi'(F)],\qquad \E\Gamma=d,
 \qquad\text{while}\qquad \E[G\psi(G)]=\E\psi'(G).
\]
The correction to the Gaussian identity is therefore
$d^{-1}\E[(\Gamma-d)\psi'(F)]$. The centered factor $\Gamma-d$ vanishes
in the first chaos and takes both signs whenever it is nonzero.
The proof turns this factor into a square.

Add an independent standard normal $X_0$ and form the holomorphic
polynomials
\[
 H(z)=F(z_1,\ldots,z_n)+\ii z_0,\qquad
 A(z)=\sum_{i=1}^n\bigl(\partial_iF(z)\bigr)^2-d ,
\]
so that $H=F+\ii X_0$ and $A=\Gamma-d$ at the real inputs. Give $z_0$
the weight $w_0=d$ and the other inputs the weight $w_i=1$. For a scale
$q\ge1$ replace each input by the complex Gaussian variable
\[
 z_i(q)=\sqrt{\tfrac{q^{w_i}+1}{2}}\,X_i
       +\ii\sqrt{\tfrac{q^{w_i}-1}{2}}\,Y_i ,
\]
with independent standard normals $Y_i$. Then $\E z_i^2=1$ for all $q$,
while $\E|z_i|^2=q^{w_i}$ grows. For a test function $g$ as in
Lemma~\ref{lem:flow} and $z=z(q)$, the functional
\[
 \Phi(q)=\E\Bigl[A(z)\,\bigl(q^{-d}\,\overline{H(z)}\bigr)^2\,
          g\bigl(q^{-d}|H(z)|^2\bigr)\Bigr]
\]
satisfies (Lemma~\ref{lem:flow})
\begin{equation}\label{eq:deriv-intro}
 q\,\Phi'(q)=-q^{-2d}\,\E\Bigl[\,|A(z)|^2\,
     k\bigl(q^{-d}|H(z)|^2\bigr)\Bigr],
 \qquad k(s)=\bigl(s^2g(s)\bigr)'' ,
\end{equation}
and has the endpoint values
\[
 \Phi(1)=\E\bigl[(\Gamma-d)(F^2-X_0^2)\,g(F^2+X_0^2)\bigr],
 \qquad \lim_{q\to\infty}\Phi(q)=0 .
\]
The derivative in \eqref{eq:deriv-intro} comes from two Gaussian
integrations by parts, one in the variance and one in the complex
inputs. By the eigenvalue equation of $F$, the first-order terms combine
into a multiple of the derivative in $\overline H$, and the factors
$q^{-d}$ are chosen so that this cancels the explicit dependence on $q$.
In the second-order term, differentiating the entire test factor
twice in $\overline H$ gives $q^{-2d}k(q^{-d}|H|^2)$. The chain rule
supplies $\sum_i w_i\overline{\partial_i H}^{\,2}=\overline A$,
which combines with $A$ to give $|A|^2$. When $k\ge0$, $\Phi$ is therefore
nonincreasing, and
\[
 \Phi(1)=\int_1^\infty q^{-2d-1}\,\E\bigl[|A(z(q))|^2
          k\bigl(q^{-d}|H(z(q))|^2\bigr)\bigr]\dd q\ \ge\ 0 .
\]

It remains to read off $\gap$ from $\Phi(1)$. By the Stein identity,
$\Phi(1)=d\,(\E B(F)-\E B(G))$ for an explicit transform $B$ of $g$
(Lemma~\ref{lem:boundary}). In Section~\ref{sec:boundary} we choose $g$
so that $k(s)=\E f(s+N^2)\ge0$ for a test function $f\ge0$ and a further
standard normal $N$, and so that $B(x)$ is, up to a quadratic
polynomial, $\int_0^\infty f(s)(|x|-\sqrt s)_+^2\dd s$. Then
$\Phi(1)=d\int_0^\infty f(s)\gap(\sqrt s)\dd s$, and removing the test
function expresses $\gap(b)/b$ as an average of $|A|^2$ against a
strictly positive Gaussian density (Proposition~\ref{prop:density}). At
$b=0$ this gives, by \eqref{eq:slope},
\[
 2d\Bigl(1-\frac{\E|F|}{c}\Bigr)=
 \int_0^1\frac{r}{\sqrt{1-r^{2d}}}\,
   \E\bigl[|A_r|^2 e^{-Q_r}\bigr]\dd r ,
\]
where $A_r$ is $A(z(1/r))$ rescaled and $Q_r\ge0$ is a quadratic
function of the rescaled $F(z(1/r))$; see \eqref{eq:lifts}
and~\eqref{eq:endpoint}. For $d\ge2$ the polynomial $A$ is not zero, so
the right side is strictly positive. This proves
Theorem~\ref{th:l1} for polynomials.

\begin{remark}
The Lean formalization (Appendix~\ref{app:lean}) obtains the case $p=1$
more directly: with $g(s)=1/(s+\varepsilon)$, so that
$k(s)=2\varepsilon^2/(s+\varepsilon)^3\ge0$, it proves that
$\Phi(1)\to2d(1-\E|F|/c)$ as $\varepsilon\downarrow0$. This paper does
not use that limit.
\end{remark}

\subsection{The extremal problem}\label{sec:extremal}
On a fixed chaos the $L^p$ norms for $1\le p<\infty$ are equivalent
by hypercontractivity~\cite[Theorem~5.10]{Janson}. For each order $d$
and exponent $p$, one can ask for the value
\[
 M_{d,p}=\sup\bigl\{\|F\|_p/\|F\|_2:\ F\in\HH_d,\ F\ne0\bigr\},
\]
and which functions, if any, attain the supremum. The
same questions can be asked about the infimum.

Janson~\cite[Corollary~7.36]{Janson} determined $M_{d,p}$ for even
integers $p\ge2$ and showed that it is attained by a Wick power
$\He_d(X_1)$; the corollary does not assert that Wick powers are the
only maximizers. He then asked whether a Wick power is a maximizer for
the other exponents~\cite[Remark~7.37]{Janson}: ``We do not know whether
this holds for other values of $p$.'' Larsson-Cohn~\cite[Proposition~5.1]{LC}
showed that for each $0<p<2$ the Wick power fails to be a maximizer in
all sufficiently high orders. He expressed the belief that the same
failure occurs for every $d\ge2$ in this range.

Theorem~\ref{th:main} gives, for $1\le p<2$,
\[
 M_{d,p}=\|G\|_p\qquad\text{for every } d\ge1 .
\]
The supremum is attained for $d=1$. For $d\ge2$ every nonzero $F\in\HH_d$
lies strictly below it. This answers Janson's question in the negative
and shows, as Larsson-Cohn expected, that a Wick power is not a
maximizer for $1\le p<2$ and $d\ge2$. For $p>2$ the theorem determines the infimum
of $\|F\|_p/\|F\|_2$ on $\HH_d\setminus\{0\}$, which is $\|G\|_p$.
For even integers $p\ge4$ this lower bound is due to Azmoodeh, Malicet,
Mijoule and Poly~\cite[Theorem~4.2(2)]{AMMP}. The theorem leaves open
the supremum for non-even $p>2$ and does not address $0<p<1$.
Table~\ref{tab:extremal} summarizes the regimes for $d\ge2$.

\begin{table}[t]
\centering
\small
\renewcommand{\arraystretch}{1.2}
\begin{tabular}{llll}
\hline
Exponent $p$ & Extremum & Value on $\HH_d\setminus\{0\}$ & Attained? \\
\hline
$1\le p<2$ & supremum & $\|G\|_p$ (Theorem~\ref{th:main}) & no \\
$p>2$ & infimum & $\|G\|_p$ (Theorem~\ref{th:main}; \cite{AMMP} for even $p$) & no \\
$p\ge4$ even & supremum & $\|\He_d(G)\|_p/\sqrt{d!}$ (\cite[Cor.~7.36]{Janson}) & yes (Wick powers) \\
$p>2$ not even & supremum & open (\cite[Rem.~7.37]{Janson}) & open \\
$0<p<1$ & supremum & open & not by Wick powers for large $d$ \cite{LC} \\
\hline
\end{tabular}
\smallskip
\caption{The $L^p$--$L^2$ extremal problem on $\HH_d$ for $d\ge2$.}\label{tab:extremal}
\end{table}

\emph{A projection norm.} Let $\Pi_d$ be the orthogonal projection of
$L^2$ onto $\HH_d$. For real-valued functions,
\[
 \|\Pi_d\|_{\infty\to1}
 =\sup_{|f|,|g|\le1}\langle\Pi_d f,g\rangle
 =\sup_{|f|\le1}\|\Pi_d f\|_2^2
 =\Bigl(\,\sup_{F\in\HH_d,\ \|F\|_2=1}\E|F|\Bigr)^2 .
\]
The second equality follows from
$\langle\Pi_d f,g\rangle=\langle\Pi_d f,\Pi_d g\rangle$ by the
Cauchy--Schwarz inequality and the choice $g=f$; the third by duality,
testing against $\operatorname{sgn}F$. Thus the norm is $c^2=2/\pi$.
For functions of $n$ inputs, write $\Pi_d^{(n)}$ for the corresponding
projection. The unit sphere of the finite-dimensional chaos is compact,
so the last supremum is attained. By strictness, for $d\ge2$ the norm
of $\Pi_d^{(n)}$ is strictly less than $2/\pi$ for every fixed $n$.

This also gives the asymptotic optimizers stated by Heilman, Jones and
Malavolta~\cite[Example~3.1]{HJM}. Put
\[
 T_n=\frac1{\sqrt{n\,d!}}\sum_{j=1}^n\He_d(X_j),
 \qquad f_n=\operatorname{sgn}T_n .
\]
Then $\|T_n\|_2=1$ and $T_n\Rightarrow G$ by the central limit theorem.
The second-moment bound gives uniform integrability of $|T_n|$, so
\[
 \|\Pi_d^{(n)} f_n\|_2
 \ge \langle\Pi_d^{(n)}f_n,T_n\rangle
 =\E|T_n|\longrightarrow c .
\]
Squaring and using the upper bound $2/\pi$ gives
$\langle\Pi_d^{(n)}f_n,f_n\rangle\to2/\pi$. For $d\ge2$
any sequence approaching this value must use a growing number of inputs.

\subsection{Vectors and complex chaoses}
For a vector $U=(U_1,\ldots,U_m)$ of elements of $\HH_d$, possibly
dependent, the Euclidean norm satisfies $\E|U|^p\le\E|Z|^p$ for
$1\le p<2$, with the reverse inequality for $p>2$, where $Z$ is a
centered Gaussian vector with the covariance of $U$
(Theorem~\ref{th:vector}). In particular, if $Q=U_1+\ii U_2$ with both
$U_1,U_2\in\HH_d$, then $\E|Q|\le(\sqrt\pi/2)\,\|Q\|_2$, the value for a standard
complex Gaussian variable.

\subsection{Organization}
Sections~\ref{sec:square} and~\ref{sec:boundary} prove the monotonicity
identity and the density formula for polynomials in finitely many
inputs. Section~\ref{sec:deductions} deduces the moment inequalities,
extends both the weak and strict inequalities to all of $\HH_d$ and proves sharpness.
Section~\ref{sec:vector} treats vectors and complex chaoses.
Appendix~\ref{app:lean} describes the accompanying Lean~4
formalization. The paper is self-contained and does not depend on it.

\section{A square from Gaussian integration by parts}\label{sec:square}

Until Section~\ref{sec:deductions}, $F$ is a real polynomial in finitely
many inputs $X_1,\ldots,X_n$ that belongs to $\HH_d$, $d\ge1$, with
$\E F^2=1$. That is, $F$ is a linear combination of products
$\prod_i\He_{\alpha_i}(X_i)$ with $\sum_i\alpha_i=d$.

\begin{remark}
Homogeneity is essential. For example
$F=(3X_1-\He_3(X_1))/\sqrt{15}$ has variance one and mixes the orders
one and three, but
$\E|F|\ge \E[F\operatorname{sgn} X_1]=4c/\sqrt{15}>c$,
using $\E|G|^3=2c$.
\end{remark}

\subsection{The real identity and its complex extension}
Regard $F$ as a polynomial $F(x_1,\ldots,x_n)$ and write
$\partial_i F$ for its partial derivatives.
Applying $x\partial_x-\partial_x^2$ to the Hermite generating function
$e^{ux-u^2/2}=\sum_{k\ge0}\He_k(x)u^k/k!$ has the same effect as
$u\partial_u$. Comparing coefficients and summing over the coordinates
gives the polynomial identity
\begin{equation}\label{eq:eigen}
 \sum_{i=1}^n (x_i \partial_i F-\partial_i^2 F)=dF.
\end{equation}
Put $\Gamma=\sum_{i=1}^n (\partial_i F(X))^2$. Integrating
$\partial_i^2 F\,\psi(F)$ by parts against the standard normal density
in $x_i$ produces $x_i\partial_i F\,\psi(F)-(\partial_i F)^2\psi'(F)$,
so for smooth $\psi$ of polynomial growth together with its derivative
\eqref{eq:eigen} gives
\begin{equation}\label{eq:stein}
 d\,\E[F\psi(F)]=\E[\Gamma\psi'(F)],\qquad \E\Gamma=d.
\end{equation}
The second assertion takes $\psi(x)=x$ and uses $\E F^2=1$. As in
Section~\ref{sec:intro}, we want to pair $\Gamma-d$ with a function of
$F$ and obtain a square. To this end we introduce a new coordinate
$z_0$, independent of the others, and allow complex arguments. We give
$z_0$ the weight $w_0=d$ and the other coordinates the weight $w_i=1$ ($1\le i\le n$), and put
\[
 H(z)=F(z_1,\ldots,z_n)+\ii z_0,\qquad
 A(z)=\sum_{i=0}^n w_i H_i(z)^2=\sum_{i=1}^n (\partial_i F(z))^2-d .
\]
Here $H_i=\partial_i H$, and the squares carry no conjugates, so $H$
and $A$ are holomorphic polynomials. The term $-d$ is the contribution
$w_0H_0^2=d\,\ii^2$ of the new coordinate; thus $A=\Gamma-d$ at real
inputs, and $A$ does not depend on $z_0$. Moreover \eqref{eq:eigen}
extends to $H$ in weighted form,
\begin{equation}\label{eq:eigenH}
 \sum_{i=0}^n w_i(z_i H_i-H_{ii})=dH,
\end{equation}
because the new term is $d\,z_0\,\ii$.
For example, if $F=X_1X_2$ in order two, the new polynomials
are $H=z_1z_2+\ii z_0$ and $A=z_1^2+z_2^2-2$. The next calculation
will produce $|A|^2$ even though $A$ itself can have either sign on
real inputs.

\subsection{One real parameter}
Take independent standard real normals $X_i,Y_i$ for $0\le i\le n$.
For $q\ge1$ put
\[
 z_i(q)=\sqrt{\frac{q^{w_i}+1}{2}}\,X_i
       +\ii\sqrt{\frac{q^{w_i}-1}{2}}\,Y_i .
\]
Then $\E z_i^2=1$ stays fixed while $\E|z_i|^2=q^{w_i}$ varies.
For $r=1/q$ write
\begin{equation}\label{eq:lifts}
 F_r=r^{d/2}F(z_1(q),\ldots,z_n(q)),\quad
 W_r=r^{d/2}z_0(q),\quad A_r=r^{d-1}A(z(q)).
\end{equation}
In particular $F_1=F(X)$, $W_1=X_0$ and $A_1=\Gamma-d$.
Here and below a subscript $r$ in $F_r$ denotes the scaled random
variable, while $\partial_i F$ denotes a spatial derivative.

These quantities extend continuously to $r=0$ in every finite
$L^p$. Indeed, each monomial $\prod z_i^{\beta_i}$ of $F$ has
$\sum_i\beta_i\le d$, and each monomial of $A$ has degree at most
$2d-2$. Substituting
$r^{w_i/2}z_i=\sqrt{(1+r^{w_i})/2}\,X_i+
\ii\sqrt{(1-r^{w_i})/2}\,Y_i$ leaves only nonnegative powers of
$r$ and gives a polynomial majorant independent of $r$.

\begin{lemma}[A monotone functional]\label{lem:flow}
Let $g$ be a real-valued smooth function on an open interval
containing $[0,\infty)$, of polynomial growth together with all its
derivatives, and set $k(s)=(s^2g(s))''$. For $q\ge1$ and $z=z(q)$ put
\[
 \Phi(q)=\E\Bigl[A(z)\,\bigl(q^{-d}\,\overline{H(z)}\bigr)^2\,
          g\bigl(q^{-d}|H(z)|^2\bigr)\Bigr].
\]
Then $\Phi$ is continuous on $[1,\infty)$, $\Phi(q)\to0$ as
$q\to\infty$,
\begin{equation}\label{eq:phi1}
 \Phi(1)=\E\bigl[(\Gamma-d)(F^2-X_0^2)\,g(F^2+X_0^2)\bigr],
\end{equation}
and, for $q>1$,
\begin{equation}\label{eq:deriv}
 q\,\Phi'(q)=-q^{-2d}\,\E\bigl[|A(z)|^2\,k\bigl(q^{-d}|H(z)|^2\bigr)\bigr].
\end{equation}
Consequently
\begin{equation}\label{eq:flow}
 \E\bigl[(\Gamma-d)(F^2-X_0^2)\,g(F^2+X_0^2)\bigr]
 =\int_0^1 r\,\E\!\left[|A_r|^2
          k\bigl(|F_r+\ii W_r|^2\bigr)\right]\dd r .
\end{equation}
\end{lemma}

\begin{proof}
Use $\partial_z=(\partial_x-\ii\partial_y)/2$ and
$\partial_{\bar z}=(\partial_x+\ii\partial_y)/2$ for $z=x+\ii y$.
Let $D(q,z,\bar z)$ be smooth with its derivatives of polynomial
growth in the spatial variables, locally uniformly in $q>1$. At $z(q)$,
\begin{equation}\label{eq:qdiff}
 q\frac{\mathrm d}{\mathrm dq}\E D
 =\E\left[q\partial_q D+\sum_{i=0}^n w_i q^{w_i}
                            D_{z_i\bar z_i}\right],\qquad q>1.
\end{equation}
Here $\partial_q$ holds the spatial arguments fixed. To see the formula,
differentiating a real Gaussian expectation in its variance gives half
the expected second derivative. Indeed,
$\partial_v\E f(\sqrt v X)=\E[X f'(\sqrt v X)]/(2\sqrt v)
=\E f''(\sqrt v X)/2$ for a standard normal $X$ and $v>0$.
Here the two variance derivatives coincide, and $\partial_x^2+\partial_y^2
=4\partial_z\partial_{\bar z}$. Real Gaussian integration by parts in
$X_i$ and $Y_i$, combined with
$\tfrac12(q^{w_i}+1)\partial_{x_i}-\tfrac{\ii}{2}(q^{w_i}-1)\partial_{y_i}
=\partial_{\bar z_i}+q^{w_i}\partial_{z_i}$, gives, for any smooth $V$ of
polynomial growth with its derivatives,
\[
 \E[\bar z_i V]=\E[V_{\bar z_i}+q^{w_i}V_{z_i}].
\]
Both formulas apply to the functions below since on compact subintervals
of $q>1$ all the required derivatives are bounded by polynomials in the
underlying real normals.

Consider $D=A(z)\,U(q,H(z))$ for a smooth function $U(q,w)$ on
$(1,\infty)\times\C$. Write $D_{\bar H}=A(z)\,U_{\bar w}(q,H(z))$ and
$D_{\bar H\bar H}=A(z)\,U_{\bar w\bar w}(q,H(z))$ for its Wirtinger
derivatives in $w$, holding the holomorphic factor $A$ fixed.
Holomorphicity of $A$ and $H$ gives $D_{\bar z_i}=D_{\bar H}\overline{H_i}$.
With $V=D_{\bar z_i}$ the last formula yields
\begin{align*}
 \E\sum_i w_i q^{w_i}D_{z_i\bar z_i}
 &=\E\sum_i w_i(\bar z_iD_{\bar z_i}-D_{\bar z_i\bar z_i})\\
 &=\E\left[d\bar H D_{\bar H}-\bar A D_{\bar H\bar H}\right].
\end{align*}
Indeed $D_{\bar z_i\bar z_i}=\overline{H_{ii}}D_{\bar H}
+\overline{H_i}^{\,2}D_{\bar H\bar H}$, so the first derivatives
combine by the conjugate of \eqref{eq:eigenH}, and the second
derivatives by the conjugate of the definition of $A$.

To cancel the first term against the explicit $q$-derivative, take
\[
 D=A(z)\,(q^{-d}\bar H)^2g(q^{-d}H\bar H),
\]
so that $\Phi(q)=\E D$. The operator $q\partial_q+d\bar w\partial_{\bar w}$
kills both $q^{-d}\bar w$ and $q^{-d}w\bar w$, so
$q\partial_q D+d\bar H D_{\bar H}=0$.
Moreover, with $h(s)=s^2g(s)$, for $w\ne0$ we have
$(q^{-d}\bar w)^2g(q^{-d}w\bar w)=w^{-2}h(q^{-d}w\bar w)$; differentiating
twice in $\bar w$ (with $w$ held fixed) and extending to $w=0$ by
continuity gives $D_{\bar H\bar H}=q^{-2d}A\,h''(q^{-d}|H|^2)
=q^{-2d}A\,k(q^{-d}|H|^2)$. This is where $A$ meets its conjugate, and
\eqref{eq:qdiff} gives \eqref{eq:deriv}.

It remains to identify the two ends. At $q=1$ the inputs are real and
\[
 D=(\Gamma-d)\,(F-\ii X_0)^2\,g(F^2+X_0^2).
\]
The imaginary part of $(F-\ii X_0)^2$ is odd in $X_0$, which proves
\eqref{eq:phi1}. At $q=1/r$ we have $A(z)=r^{1-d}A_r$ and
$q^{-d/2}H(z)=F_r+\ii W_r$, so
\[
 \Phi(1/r)=r\,\E\bigl[A_r\,\overline{(F_r+\ii W_r)}^{\,2}\,
           g(|F_r+\ii W_r|^2)\bigr],
\]
which tends to zero as $r\downarrow0$ because of the factor $r$.
By \eqref{eq:deriv} and $q^{-2d}|A(z)|^2=r^2|A_r|^2$, the derivative
of $\Phi(1/r)$ on $(0,1)$ is exactly the integrand in \eqref{eq:flow}.
The polynomial majorants after \eqref{eq:lifts} and the growth bounds on
$g,k$ give continuous extensions of both the function and this integrand
to $[0,1]$ by dominated convergence. Integrating on compact subintervals
and passing to the endpoints proves \eqref{eq:flow}.
\end{proof}

In particular $\Phi(1/r)$ is real, since its derivative is real and
its limit at zero is zero. It is nondecreasing in $r$ whenever $k\ge0$.

\section{Recovering the squared excess}\label{sec:boundary}

We now choose $g$ so that $\Phi(1)$ tests $\gap$. The reason for
differentiating twice in the next lemma is that the second derivative
of $(x-b)_+^2$ is the step function $2\one_{\{x>b\}}$ away from $b$.

\begin{lemma}[Boundary calculation]\label{lem:boundary}
Let $Y$ be a standard normal variable and let $g$ be as in
Lemma~\ref{lem:flow}. For $h(s)=s^2g(s)$ put
\[
 a(x,y)=(x^2-y^2)g(x^2+y^2),\quad
 \alpha(x)=\E a(x,Y),\quad B(x)=x\int_0^x\alpha(t)\dd t-\alpha(x).
\]
Then $\Phi(1)=d(\E B(F)-\E B(G))$, and
\begin{equation}\label{eq:Bpp}
 B''(x)=2\E[(h'-2h'')(x^2+Y^2)] .
\end{equation}
\end{lemma}

\begin{proof}
By \eqref{eq:phi1} and independence of $X_0$, $\Phi(1)=\E[(\Gamma-d)\alpha(F)]$.
Apply \eqref{eq:stein} to the primitive of $\alpha$ vanishing at zero.
This gives $\E[(\Gamma-d)\alpha(F)]=d\,\E B(F)$.
Ordinary Gaussian integration by parts gives $\E B(G)=0$.

For the derivative, $B''=2\alpha+x\alpha'-\alpha''$. Write
$s=x^2+y^2$. Direct differentiation gives two identities with the
same remainder,
\[
 \begin{aligned}
 2a+xa_x&=2h'(s)+yR(x,y),\\
 a_{xx}&=4h''(s)+R_y(x,y),\\
 R(x,y)&=-2y\big[3g(s)+(3x^2+y^2)g'(s)\big].
 \end{aligned}
\]
For instance, in the first line the coefficients left after subtracting
$2h'$ are $-6y^2$ and $-2y^2(3x^2+y^2)$. In the second line the
coefficients of $g,g',g''$ in $a_{xx}$ are $2$, $10x^2-2y^2$ and
$4x^2(x^2-y^2)$. Subtract the second line from the first and average
over $Y$. The remainders cancel since $\E[Y R(x,Y)]=\E R_y(x,Y)$.
\end{proof}

\subsection{Inverting the Gaussian average}
Take a smooth test function $f$ compactly supported in $(0,\infty)$,
extend it by zero to $\R$ and write $J(s)=\int_0^s f(v)\dd v$. We want the right side of
\eqref{eq:Bpp} to be $2J(x^2)$ up to a constant. A constant is harmless
because $F$ and $G$ have equal second moments.

Let $N$ be a further independent standard normal. The variable
$Y^2+N^2$ has density $\tfrac12 e^{-u/2}$ on $u>0$ by polar
coordinates. Hence, for $s\ge0$,
\begin{equation}\label{eq:exp}
 \E[(J-2J')(s+Y^2+N^2)]
 =-\int_0^\infty \frac{\mathrm d}{\mathrm du}
         \big(e^{-u/2}J(s+u)\big)\dd u=J(s).
\end{equation}
This identity suggests taking
\[
 k(s)=\E f(s+N^2),\qquad h(s)=\int_0^s (s-v)k(v)\dd v,\qquad
 g(s)=\int_0^1(1-t)k(ts)\dd t.
\]
Then $s^2g(s)=h(s)$ even at zero, $h''=k$, and $g$ and all its
derivatives are bounded. Since $h'(s)=\E[J(s+N^2)-J(N^2)]$ and
$h''(s)=\E J'(s+N^2)$, we have
$(h'-2h'')(s)=\E[(J-2J')(s+N^2)]-\E J(N^2)$, so \eqref{eq:Bpp} and
\eqref{eq:exp} give
\[
 B''(x)=2J(x^2)-2\E J(N^2).
\]
The function $B$ is even. Integrating twice and using
$J(t^2)=\int_0^\infty f(s)\one_{\{\sqrt s<t\}}\dd s$ for $t\ge0$ gives
\[
 B(x)=B(0)-x^2\E J(N^2)+
       \int_0^\infty f(s)(|x|-\sqrt s)_+^2\dd s.
\]
All integrals against $f$ here are absolutely convergent, also after
averaging over $F$ or $G$, by compact support and the second moment.
The first two terms cancel in the difference of expectations. Lemmas
\ref{lem:flow} and~\ref{lem:boundary} therefore give
\begin{equation}\label{eq:measure}
 d\int_0^\infty f(s)\gap(\sqrt s)\dd s
 =\int_0^1 r\,\E\!\left[|A_r|^2
             f\big(|F_r+\ii W_r|^2+N^2\big)\right]\dd r .
\end{equation}
Taking $f\ge0$ shows that $\gap(\sqrt s)\dd s$ is a positive measure
on $(0,\infty)$. We next compute its density pointwise, since this also
settles strictness.

\subsection{A formula down to the origin}
Fix $0<r<1$ and condition on the pairs $(X_i,Y_i)$ with
$i\ge1$, called the old variables. They determine both $F_r$, which we write $u+\ii v$, and
$A_r$, since $A$ does not involve $z_0$. The remaining variables
$X_0,Y_0,N$ are independent of them, and
$\ii W_r=-\sqrt{(1-r^d)/2}\,Y_0+\ii\sqrt{(1+r^d)/2}\,X_0$. Hence,
conditionally on the old variables, the vector
\[
 \big(\Re(F_r+\ii W_r),\ \Im(F_r+\ii W_r),\ N\big)
\]
has independent Gaussian coordinates with means $(u,v,0)$ and
variances $((1-r^d)/2,(1+r^d)/2,1)$, while $|A_r|^2$ is constant.
Denote the conditional density of this vector by
\begin{equation}\label{eq:density}
 p_r(x,y,z)=\frac{\exp\!\left(-\frac{(x-u)^2}{1-r^d}
                 -\frac{(y-v)^2}{1+r^d}-\frac{z^2}{2}\right)}
                 {\pi\sqrt{2\pi}\sqrt{1-r^{2d}}}.
\end{equation}
For $0<r<1$ this is strictly positive everywhere. Let $\sigma_2$ be
the uniform \emph{probability} measure on the unit sphere in $\R^3$.

\begin{proposition}\label{prop:density}
For $b>0$,
\begin{equation}\label{eq:sphere}
 \frac{\gap(b)}{b}
 =\frac{2\pi}{d}\int_0^1 r\,\E\!\left[|A_r|^2
                \int_{S^2}p_r(b\theta)\dd\sigma_2(\theta)\right]\dd r .
\end{equation}
The right side is continuous for $b\ge0$. At zero the formula becomes
\begin{equation}\label{eq:endpoint}
 2d\left(1-\frac{\E|F|}{c}\right)=
 \int_0^1\frac{r}{\sqrt{1-r^{2d}}}\,
   \E\left[|A_r|^2 e^{-Q_r}\right]\dd r,\qquad
 Q_r=\frac{(\Re F_r)^2}{1-r^d}+\frac{(\Im F_r)^2}{1+r^d}.
\end{equation}
\end{proposition}

\begin{proof}
In \eqref{eq:measure} put $s=b^2$ on the left and integrate in polar
coordinates on the right. The respective radial factors are $2b$ and
$4\pi b^2$, and $|A_r|^2$ comes out of the conditional expectation.
Both sides are now integrals of $f(b^2)$ against locally integrable
functions of $b$ (by Tonelli's theorem and the bound below). Since $b\mapsto b^2$
is a diffeomorphism of $(0,\infty)$, the tests $f(b^2)$ run through all
smooth compactly supported functions there. This gives
\eqref{eq:sphere} almost everywhere. The left
side is continuous on $b>0$ by dominated convergence. For the right
side use
\[
 p_r\le(\pi\sqrt{2\pi}\sqrt{1-r^{2d}})^{-1},
 \qquad \sup_{0<r<1}\E |A_r|^2<\infty .
\]
The singularity is integrable. Thus equality holds everywhere on
$b>0$ and the right side extends continuously to zero. Now
$\lim_{b\downarrow0}\gap(b)/b=2(c-\E|F|)$ by differentiating each
squared excess under the expectation, using the bound $2|F|$ or
$2|G|$. Substitution of \eqref{eq:density} gives \eqref{eq:endpoint}.
\end{proof}

\begin{corollary}\label{cor:finite}
Let $F\in\HH_d$ be a polynomial in finitely many inputs, with
$\E F^2=1$. Then $\gap(b)\ge0$ for all $b>0$ and $\E|F|\le c$. If
$d\ge2$, both inequalities are strict; if $d=1$, both are equalities.
\end{corollary}

\begin{proof}
The right sides of \eqref{eq:sphere} and \eqref{eq:endpoint} are
nonnegative. If $d=1$, $F$ is a standard normal variable and there is
nothing to prove. Let $d\ge2$ and let $P$ be the homogeneous part of
$F$ of degree $d$; it is not zero, because the part of degree $d$ of
$\prod_i\He_{\alpha_i}(x_i)$ is the monomial $\prod_ix_i^{\alpha_i}$.
The part of degree $2d-2\ge2$ of $A$ is $\sum_{i\ge1}(\partial_i P)^2$,
which is not the zero polynomial: on real arguments it is a sum of
squares of real polynomials, not all zero. So $A$ is a nonzero
polynomial. For $0<r<1$ the law of $(z_1(1/r),\ldots,z_n(1/r))$
has a positive density on $\C^n$, whence $\E|A_r|^2>0$. Since $p_r$
is positive everywhere, the right sides of \eqref{eq:sphere}
and \eqref{eq:endpoint} are
strictly positive.
\end{proof}

\section{Moments, infinitely many inputs and sharpness}\label{sec:deductions}

\subsection{Integrating the threshold}
For $x\ge0$ the two elementary integral identities are
\begin{align*}
 \int_0^\infty b^{p-3}(x-b)_+^2\dd b
 &=\frac{2x^p}{p(p-1)(p-2)} &&(p>2),\\
 \int_0^\infty b^{p-3}\big[x^2-(x-b)_+^2\big]\dd b
 &=\frac{2x^p}{p(p-1)(2-p)} &&(1<p<2).
\end{align*}
For $x>0$ substitute $b=xt$ and integrate separately below and above
$t=1$. In the second line the bracket is at most $\min(x^2,2xb)$,
which gives convergence at both ends. Let $F$ have finite moments of
all orders and $\E F^2=1$. Tonelli's theorem applied to each
nonnegative integrand gives, for $1<p<\infty$ with $p\ne2$,
\begin{equation}\label{eq:integrate-gap}
 \E|F|^p-\E|G|^p
 =\frac{p(p-1)(p-2)}{2}\int_0^\infty b^{p-3}\gap(b)\dd b.
\end{equation}
The prefactor is positive for $p>2$ and negative for $1<p<2$. For a
polynomial $F\in\HH_d$, Corollary~\ref{cor:finite} gives $\gap\ge0$,
with $\gap>0$ on $(0,\infty)$ when $d\ge2$. This proves
\eqref{eq:moments} for $1<p<\infty$, $p\ne2$, including strictness. The case $p=1$ is
Corollary~\ref{cor:finite}. This proves parts (i)--(iii) of
Theorem~\ref{th:main} for polynomials in finitely many inputs.

\subsection{Infinitely many inputs}
We use the following form of hypercontractivity
(compare~\cite[Theorem~5.10]{Janson}). For a real polynomial
$P\in\HH_j$ in finitely many inputs and any even integer $m\ge2$,
\begin{equation}\label{eq:even}
 \|P\|_m\le(m-1)^{j/2}\|P\|_2 .
\end{equation}
The cases $j=0$ and $m=2$ are immediate. For $j\ge1$ the first
identity in \eqref{eq:stein} applies to $P$ with $j$ in place of $d$,
regardless of normalization. Taking $\psi(x)=x$ gives
\begin{equation}\label{eq:energy}
 \sum_i\|\partial_i P\|_2^2=j\|P\|_2^2 .
\end{equation}
For $m>2$, take $\psi(x)=x^{m-1}$ instead and apply H\"older's inequality
to each summand to get
\[
 j\|P\|_m^m=(m-1)\sum_i\E[P^{m-2}(\partial_i P)^2]
 \le(m-1)\|P\|_m^{m-2}\sum_i \|\partial_i P\|_m^2.
\]
Each derivative lies in $\HH_{j-1}$, since $\He_k'=k\He_{k-1}$. For
$P\ne0$, divide by $j\|P\|_m^{m-2}$ and use induction on $j$ together
with \eqref{eq:energy} to obtain \eqref{eq:even}.

Let now $F\in\HH_d$ be arbitrary with $\E F^2=1$, and let $F^{(n)}$ be
its orthogonal projection onto the span of the products
$\prod_i\He_{\alpha_i}(X_i)$ with $\sum_i\alpha_i=d$ that involve only
$X_1,\ldots,X_n$. This span is finite-dimensional, so $F^{(n)}$ is a
polynomial in $\HH_d$. These spans increase with dense union in
$\HH_d$, so $F^{(n)}\to F$ in $L^2$. By \eqref{eq:even} applied to
$F^{(n)}-F^{(n')}$, the sequence is Cauchy in $L^m$ for each even
$m\ge2$. Its limit must be $F$. Taking $m$ arbitrarily large gives
$F^{(n)}\to F$ in every finite $L^p$ and finiteness of all moments.
Since $\|F^{(n)}\|_2\to1$, the normalized projections
$P_n=F^{(n)}/\|F^{(n)}\|_2$ have the same limits. The map
$x\mapsto(|x|-b)_+$ is $1$-Lipschitz, so $(|P_n|-b)_+$ converges
in $L^2$ to $(|F|-b)_+$. Thus $D_{P_n}(b)\to D_F(b)$, and parts (i)
and (ii) of
Theorem~\ref{th:main}, and \eqref{eq:l1}, hold on all of $\HH_d$.

\subsection{Why strictness survives the limit}
Suppose $d\ge2$. For any variance-one $P\in\HH_d$ write
\[
 S_P(b)=D_P(b)/b\quad(b>0),\qquad S_P(0)=2(c-\E|P|).
\]
For $P=P_n$, Proposition~\ref{prop:density}
expresses $S_P(b)$ by the right side of \eqref{eq:sphere}, including
at $b=0$. Fix $b\ge0$. We will bound this integral away from zero
uniformly in all sufficiently large $n$. We first find a fixed Hermite
coefficient that forces $\E|A_r|^2$ to stay positive. We then use
$|A_r|^2$ as a weight and bound the average density from below.
Throughout, $P_r,A_r,p_r$ are the lifts and density for $P$.

\smallskip
\noindent\emph{A coefficient that persists.}
Write $H_\alpha(X)=\prod_j\He_{\alpha_j}(X_j)$. Since $F\ne0$, choose
$\alpha$ of order $d$ with $\langle F,H_\alpha\rangle\ne0$, choose $i$
with $\alpha_i>0$, and put $\beta=\alpha-e_i$. Once $\alpha_j=0$ for
all $j>n$, Gaussian integration by parts and the Hermite
recurrence $(X_i-\partial_i)H_\beta=H_\alpha$ give
\[
 \langle\partial_i P,H_\beta\rangle
 =\langle P,H_\alpha\rangle
 =\frac{\langle F,H_\alpha\rangle}{\|F^{(n)}\|_2},
 \qquad
 \|\partial_i P\|_2^2\ge
 \eta:=\frac{|\langle F,H_\alpha\rangle|^2}{\|H_\beta\|_2^2}>0 ,
\]
where we used $\|F^{(n)}\|_2\le1$ and Cauchy--Schwarz.
For a polynomial $R$ in a single chaos, two integrations by parts give
\[
 \E[R^2\He_2(X_i)]=\E[\partial_i^2(R^2)]=2\|\partial_iR\|_2^2,
\]
since $\partial_i^2R$ vanishes or is orthogonal to $R$. Apply this to
each $R=\partial_jP$ and use \eqref{eq:energy} on $\partial_i P$.
As $A(X)=\sum_j(\partial_jP)^2-d$, we get
\begin{equation}\label{eq:fixed-coefficient}
 \E[A(X)\He_2(X_i)]=2\sum_j\|\partial_j\partial_iP\|_2^2
 =2(d-1)\|\partial_iP\|_2^2\ge2(d-1)\eta .
\end{equation}

\smallskip
\noindent\emph{Transport to the complex inputs.}
Set $z=(z_j(1/r))_{1\le j\le n}$ for $0<r<1$. Since
$\E z_j^2=1$ and $\E|z_j|^2=1/r$, the Gaussian generating function gives
\[
 \E\big[e^{s z_j-s^2/2}e^{t\overline{z_j}-t^2/2}\big]=e^{st/r}.
\]
Comparing coefficients and using independence gives, for multi-indices
$\mu,\nu$,
\[
 \E[H_\mu(z)\overline{H_\nu(z)}]
 =\one_{\mu=\nu}\,\mu!\,r^{-|\mu|},
 \qquad \mu!=\prod_j\mu_j! .
\]
Thus $\E|P_r|^2=1$ since $P$ has order $d$. Expanding $A$ in Hermite
polynomials, only the coefficient of $\He_2(z_i)$ contributes to
\[
 \E[A(z)\overline{\He_2(z_i)}]=r^{-2}\E[A(X)\He_2(X_i)] .
\]
Since $\E|\He_2(z_i)|^2=2r^{-2}$ and $A_r=r^{d-1}A(z)$, Cauchy--Schwarz
and \eqref{eq:fixed-coefficient} imply
\begin{equation}\label{eq:lift-lower}
 \E|A_r|^2\ge \tfrac12 r^{2d-4}\bigl(\E[A(X)\He_2(X_i)]\bigr)^2
 \ge 2(d-1)^2r^{2d-4}\eta^2 .
\end{equation}

\smallskip
\noindent\emph{The density weight.}
Put $M=2d-2$ and $K=\sum_{j=0}^M3^j$. A real polynomial $R$ of degree
at most $M$ in the independent real inputs $(X,Y)$ has an orthogonal
Hermite decomposition $R=\sum_{j=0}^M R_j$ by order. By \eqref{eq:even}
with $m=4$ and Cauchy--Schwarz,
\[
 \|R\|_4\le\sum_{j=0}^M 3^{j/2}\|R_j\|_2\le\sqrt K\,\|R\|_2 .
\]
For a complex polynomial $V$ of degree at most $M$, this gives
\[
 \big\||V|^2\big\|_2\le\|\Re V\|_4^2+\|\Im V\|_4^2\le K\,\E|V|^2 .
\]
This applies to both $A_r$ and $P_r$, since $d\le 2d-2$.

Fix $r\in[1/2,3/4]$. The factor $|A_r|^2$ and the density $p_r$
depend on the same inputs. To keep track of this dependence, set
$Z=|A_r|^2$ and take expectations under the probability measure with
density $Z/\E Z$ relative to the original law. This is well defined by
\eqref{eq:lift-lower}. Denote this expectation by $\E_Z$.
Applying Cauchy--Schwarz under the original law gives
\[
 \E_Z|P_r|^2=\frac{\E[Z|P_r|^2]}{\E Z}
 \le\frac{\|Z\|_2\,\big\||P_r|^2\big\|_2}{\E Z}
 \le K^2\E|P_r|^2=K^2 .
\]
For $\theta\in S^2$ write the exponential in $p_r(b\theta)$
in \eqref{eq:density} as $e^{-Q}$. Since $1-r^d\ge1/4$,
\[
 0\le Q\le4\,|b\theta-(\Re P_r,\Im P_r,0)|^2
 \le8(b^2+|P_r|^2).
\]
Thus $\E_Z Q\le T:=8(b^2+K^2)$ uniformly in $\theta$. Jensen's
inequality for $t\mapsto e^{-t}$ gives
\[
 \frac{\E[Zp_r(b\theta)]}{\E Z}
 =\frac{\E_Z e^{-Q}}{\pi\sqrt{2\pi}\sqrt{1-r^{2d}}}
 \ge\frac{e^{-T}}{\pi\sqrt{2\pi}} .
\]
Average over the sphere and restrict the nonnegative integral in
\eqref{eq:sphere} to $[1/2,3/4]$. By \eqref{eq:lift-lower},
\[
 S_{P_n}(b)\ge
 \frac{4(d-1)^2\eta^2 e^{-T}}{d\sqrt{2\pi}}
 \int_{1/2}^{3/4} r^{2d-3}\dd r>0 .
\]
The right side is independent of $n$. Since $P_n\to F$ in $L^2$,
we obtain $S_F(b)>0$ at every fixed $b\ge0$. At zero this gives
$\E|F|<c$, and for $b>0$ it gives $\gap(b)>0$. Now
\eqref{eq:integrate-gap} gives strictness for $1<p<\infty$, $p\ne2$.
Together with the Gaussian case $d=1$, this proves part~(iii) of
Theorem~\ref{th:main} and, by scaling,
Theorem~\ref{th:l1}.

\subsection{Sharpness at a fixed order}
For independent copies $U_j$ of $X_1\cdots X_d$ on disjoint blocks of
coordinates, $S_n=n^{-1/2}\sum_{j=1}^n U_j$ belongs to $\HH_d$ and
has variance one. The central limit theorem gives $S_n\Rightarrow G$.
For any fixed finite $p\ge1$, choose an even integer $m>\max(p,2)$.
By \eqref{eq:even}, $\sup_n\E|S_n|^m<\infty$, so uniform
integrability gives convergence of the absolute $p$th moments and of
each squared excess. This proves part (iv) of
Theorem~\ref{th:main} and completes its proof.

\begin{remark}
The same argument applies to any variance-one sequence in $\HH_d$ that
converges in law to $G$. By the fourth moment theorem of Nualart and
Peccati~\cite{NP}, these are exactly the sequences with
$\E F_n^4\to3$.
\end{remark}

\section{Vectors and complex chaoses}\label{sec:vector}

Let $U=(U_1,\ldots,U_m)$, $m\ge1$, have components in $\HH_d$, $d\ge1$.
They may be dependent. Write $C=\E[UU^\top]$ and let $Z_C$ be a
centered Gaussian vector of covariance $C$, possibly singular. Let
$\chi_m$ be the length of a standard real Gaussian vector in $\R^m$.

\begin{theorem}\label{th:vector}
For $1\le p<2$,
\begin{equation}\label{eq:vector}
 \E|U|^p\ \le\ \E|Z_C|^p\
 \le\ \left(\frac{\tr C}{m}\right)^{p/2}\E\chi_m^p .
\end{equation}
Both inequalities reverse for $2<p<\infty$. Let $p\ne2$. If $d\ge2$ and
$U\ne0$, the first inequality is strict. The second is an equality
exactly when $C$ is a scalar matrix. At $p=2$ all three quantities are
$\tr C$.
\end{theorem}

\begin{proof}
For fixed $a\in\R^m$, compare $a^\top U$ with $a^\top Z_C$ using
Theorem~\ref{th:main}, since their common second moment is
$a^\top C a$ (if it vanishes, both are zero). Integrate over an
independent standard normal vector $a$. Conditional on $U$, the
projection $a^\top U$ has the law of $|U|G$, and likewise for $Z_C$.
The common factor $\E|G|^p$ cancels. The vectors $a$ for which
$a^\top U=0$ in $L^2$ are exactly those in $\ker C$. If $U\ne0$ this
is a proper subspace of Gaussian measure zero, so for $d\ge2$ and
$p\ne2$ the scalar comparison is strict for almost every $a$.

For the second, write $Z_C=C^{1/2}a$ in law. Conditional on $|a|$,
the mean of $a^\top C a$ is $|a|^2\tr C/m$ by rotational symmetry.
Jensen's inequality for $t^{p/2}$ gives the result. For $p\ne2$
equality requires the quadratic form to be constant almost everywhere
on the unit sphere, hence everywhere by continuity. Evaluating at the
eigenvectors shows that this is equivalent to $C$ being scalar.
Finally, at $p=2$ summing the coordinate second moments gives
$\E|U|^2=\E|Z_C|^2=\tr C$, and $\E\chi_m^2=m$.
\end{proof}

For a complex chaos $Q=U_1+\ii U_2$ with $U_1,U_2\in\HH_d$ put
$\sigma^2=\E|Q|^2$ and let $Z=(G_1+\ii G_2)/\sqrt2$ for independent
standard normals. Since $|Z|^2$ has the unit exponential law, the case
$m=2$ of \eqref{eq:vector} (both inequalities) reads
\[
 \E|Q|^p \ \le\ \sigma^p\Gamma_{\rm E}(1+p/2)\quad(1\le p<2),
 \qquad
 \E|Q|^p \ \ge\ \sigma^p\Gamma_{\rm E}(1+p/2)\quad(p>2),
\]
where $\Gamma_{\rm E}$ is Euler's gamma function. In particular
$\E|Q|\le(\sqrt\pi/2)\sigma$. If $d\ge2$ and $Q\ne0$, these comparisons
are strict.

Take independent standard complex normals $(X_j+\ii Y_j)/\sqrt2$,
with all real inputs independent standard normals. A Wick product of
$a$ unbarred and $b$ conjugated factors has total order $d=a+b$.
Indeed, expand by multilinearity in the real inputs and replace each
monomial by the corresponding product of monic Hermite polynomials.
Both parts then belong to $\HH_d$, also for linear combinations at
fixed total order.

For sharpness at any fixed bidegree $(a,b)$, use $d$ distinct inputs
and conjugate the last $b$. Their ordinary product is already Wick
ordered. It has second absolute moment one by independence, and rotating
just one input shows that its law is rotation invariant, even when
$a=b$. Thus its real and imaginary parts are centered with covariance
matrix $I_2/2$. By the two-dimensional central limit theorem, the sum of
$n$ independent copies divided by $\sqrt n$ converges in law to $Z$.
For any finite $p\ge1$, applying \eqref{eq:even} to both parts with
an even $m>p$ gives a uniform $L^m$ bound, hence convergence of the
absolute $p$th moments.

\appendix
\section{The Lean formalization}\label{app:lean}

The ancillary directory \code{anc/} contains a standalone Lean~4 package
depending only on Mathlib. This appendix gives the main scalar statement,
maps the results of the paper to their Lean declarations and explains
the differences between the proofs.

\smallskip
\noindent\textit{Definitions and main scalar statement.}
The file \code{Chaos/Statement.lean} imports only \code{Mathlib} and
contains the definitions needed to read the results, with no proof
infrastructure; \code{Chaos/Moments.lean} states the scalar comparisons.
On the $n$-fold standard Gaussian product measure, homogeneous chaos of
order $k$ is defined on real multivariate polynomials by a degree bound
and the Ornstein--Uhlenbeck eigenvalue equation, and
\code{Chaos.janson_moments} (for $p\in\R$) reads directly in
those terms:
\begin{quote}\raggedright\footnotesize\ttfamily
def gaussianMeasure (n : $\N$) : Measure (Fin n $\to$ $\R$) :=\\
\hspace*{1.2em}Measure.pi fun \detokenize{_} $\mapsto$ gaussianReal 0 1\\[4pt]
def ornsteinUhlenbeck (F : MvPolynomial (Fin n) $\R$) : MvPolynomial (Fin n) $\R$ :=\\
\hspace*{1.2em}$\textstyle\sum$ i, (pderiv i (pderiv i F) - X i * pderiv i F)\\[4pt]
def IsRealChaos (k : $\N$) (F : MvPolynomial (Fin n) $\R$) : Prop :=\\
\hspace*{1.2em}F.totalDegree $\le$ k $\land$ ornsteinUhlenbeck F = -((k : MvPolynomial (Fin n) $\R$) * F)\\[6pt]
theorem \detokenize{janson_moments} (hd : 0 < d) (hF : IsRealChaos d F) (hp : 1 $\le$ p) :\\
\hspace*{1.2em}let $\sigma$ := $\surd$($\textstyle\int$ x, eval x F \textasciicircum{} 2 $\partial$gaussianMeasure n)\\
\hspace*{1.2em}let M := $\textstyle\int$ x, |eval x F| \textasciicircum{} p $\partial$gaussianMeasure n\\
\hspace*{1.2em}let G := $\sigma$ \textasciicircum{} p * $\textstyle\int$ z : $\R$, |z| \textasciicircum{} p $\partial$gaussianReal 0 1\\
\hspace*{1.2em}(p $\le$ 2 $\to$ M $\le$ G) $\land$ (2 $\le$ p $\to$ G $\le$ M) $\land$ (M = G $\leftrightarrow$ p = 2 $\lor$ d = 1 $\lor$ F = 0)
\end{quote}
This agrees with the Hermite definition of Section~\ref{sec:intro}: the
Hermite products form a triangular basis of the polynomials and
diagonalize $\Delta-x\cdot\nabla$. The package proves both equivalence
with the closed Hermite span in $L^2$
(\code{Core.mem_wienerChaos_iff_chaos}) and that the degree bound in
\code{IsRealChaos} follows automatically from the eigenvalue equation
(\code{isRealChaos_iff_ornsteinUhlenbeck}, giving the companion entry
point \code{janson_moments_of_ornsteinUhlenbeck}).

\smallskip
\noindent\textit{Correspondence with the paper.}
Table~\ref{tab:lean} lists the principal formalized results and their
locations in \code{anc/}. The scalar theorems
\code{janson_moments} and \code{janson_moments_countable} give both
directions and the equality cases, including $p=2$. The vector and
complex comparisons combine the two directions by proving
$(p-2)(M-R)\ge0$, with $M$ the moment under study and $R$ its reference
moment. For example, in the first comparison of \eqref{eq:vector},
$R=\E_a(a^\top C a)^{p/2}$ for a standard Gaussian vector $a$.
These signed inequalities encode the comparisons for $p\ne2$.
At $p=2$ the factor vanishes identically, so the common value $\tr C$
comes from the separate second-moment calculation in the proof of
Theorem~\ref{th:vector}.

\begin{table}[t]
\centering
\footnotesize
\setlength{\tabcolsep}{4pt}
\newcommand{\tcode}[1]{\texttt{\detokenize{#1}}}
\renewcommand{\arraystretch}{1.18}
\begin{tabular}{lll}
\hline
Paper result & Declaration in \tcode{Chaos} & File under \tcode{anc/Chaos/} \\
\hline
Eigenvalue characterization & \tcode{isRealChaos_iff_ornsteinUhlenbeck} & \tcode{Moments.lean} \\
Equivalence with $L^2$ span & \tcode{Core.mem_wienerChaos_iff_chaos} & \tcode{Core/EntropyRepresentation.lean} \\
Theorem~\ref{th:main}(i), (iii), finite $n$ & \tcode{real_squared_excess} & \tcode{Moments.lean} \\
 & \tcode{real_squared_excess_strict} & \tcode{Moments.lean} \\
Theorem~\ref{th:main}(ii), (iii), finite $n$ & \tcode{janson_moments} & \tcode{Moments.lean} \\
 & \tcode{real_moment_compare_strict} & \tcode{Moments.lean} \\
Theorem~\ref{th:l1}, finite $n$ & \tcode{real_l1_le}, \tcode{real_l1_eq_iff} & \tcode{MainResult.lean} \\
Theorem~\ref{th:main}(i)--(iii) on $\HH_d$ & \tcode{real_squared_excess_countable} & \tcode{Countable.lean} \\
 & \tcode{real_squared_excess_eq_iff_countable} & \tcode{Countable.lean} \\
 & \tcode{janson_moments_countable} & \tcode{Countable.lean} \\
Theorem~\ref{th:l1} on $\HH_d$ & \tcode{real_l1_countable} & \tcode{Countable.lean} \\
 & \tcode{real_l1_lt_countable} & \tcode{Countable.lean} \\
Bound \eqref{eq:even} on $\HH_d$ & \tcode{Core.even_moment_countable} & \tcode{Core/MomentCountable.lean} \\
Theorem~\ref{th:vector} (finite $n$) & \tcode{vector_moment_compare} & \tcode{VectorMoments.lean} \\
 & \tcode{gaussian_moment_trace} & \tcode{VectorIsotropic.lean} \\
 & \tcode{vector_moment_trace} & \tcode{VectorIsotropic.lean} \\
 & \tcode{vector_moment_isotropic} & \tcode{IsotropicMoments.lean} \\
Theorem~\ref{th:vector} on $\HH_d$ & \tcode{vector_moment_compare_countable} & \tcode{Countable.lean} \\
 & \tcode{vector_moment_trace_countable} & \tcode{Countable.lean} \\
 & \tcode{vector_moment_isotropic_countable} & \tcode{Countable.lean} \\
Complex chaos, $p=1$ & \tcode{pair_l1_le}, \tcode{pair_l1_lt} & \tcode{MainResult.lean} \\
 & \tcode{pair_l1_countable} & \tcode{Countable.lean} \\
Complex chaos, Wick tensors & \tcode{pair_moment_compare} & \tcode{IsotropicMoments.lean} \\
\quad and $\Gamma_{\rm E}(1+p/2)$ & \tcode{pair_moment_compare_gamma} & \tcode{IsotropicMoments.lean} \\
 & \tcode{complexWick_moment_compare_gamma} & \tcode{IsotropicMoments.lean} \\
 & \tcode{pair_moment_compare_countable_gamma} & \tcode{Countable.lean} \\
 & \tcode{realWick_moment_compare} & \tcode{Moments.lean} \\
Theorem~\ref{th:main}(iv) & \tcode{real_sharp} & \tcode{Sharpness.lean} \\
Complex bidegree sharpness & \tcode{complexWick_sharp} & \tcode{Sharpness.lean} \\
Proposition~\ref{prop:density}, \eqref{eq:endpoint} & \tcode{density_endpoint} & \tcode{Density.lean} \\
Proposition~\ref{prop:density}, \eqref{eq:sphere} & \tcode{density_sphere} & \tcode{DensitySphere.lean} \\
\quad continuity at $b=0$ & \tcode{continuous_sphereSide} & \tcode{DensitySphere.lean} \\
\hline
\end{tabular}
\smallskip
\caption{Principal formalized results and their locations in \code{anc/}.}\label{tab:lean}
\end{table}

\smallskip
\noindent\textit{Scope.}
The package proves the comparisons on the closed chaos, including
strictness, and the density identities for polynomials. It evaluates
the complex Gaussian moment as $\Gamma_{\rm E}(1+p/2)$
(\code{integral_norm_stdComplexCoord_rpow}). The sharpness statements
give one sequence of normalized block sums for each order or bidegree,
with moment convergence for every finite $p\ge1$ and, in the real case,
convergence of squared excesses at every positive threshold.
The general smooth test identities in Lemmas~\ref{lem:flow}
and~\ref{lem:boundary}, the remarks and the projection norm calculation
in Section~\ref{sec:extremal} are not separate Lean statements.

\smallskip
\noindent\textit{How the formal proof differs.}
The formal proof first establishes the $L^1$ inequality and its
strictness from a functional of the same form as $\Phi$ in
Lemma~\ref{lem:flow}, with the regularized test function $g_\varepsilon(s)=1/(s+\varepsilon)$
($\varepsilon>0$), whose kernel is
$k_\varepsilon(s)=2\varepsilon^2/(s+\varepsilon)^3$, by letting
$\varepsilon\downarrow0$ in $\Phi(1)$. For the threshold comparison it
applies the identity \eqref{eq:flow} to finite linear combinations of
the $g_\varepsilon$ and uses a rational approximation argument to
supply the sign of the combined kernel. Section~\ref{sec:boundary}
instead constructs the smooth test function directly by inverting the
two-dimensional Gaussian average. The formal density formula follows the
same regularized route: it lets $\varepsilon\downarrow0$ inside the
integral over $r$, and, for $b>0$, tests the regularized identity
against cutoffs that concentrate on the sphere of radius $b$.
For strictness on the closed chaos, \code{Chaos/Core/CountableStrict.lean}
uses a fourth-moment estimate and the Paley--Zygmund and Markov
inequalities. The proof here uses the fourth-moment estimate to apply
Jensen's inequality under a weighted probability measure.

\smallskip
\noindent\textit{Verification.}
The package pins Lean and Mathlib to version 4.36.0. Inside \code{anc/},
the following commands fetch precompiled Mathlib artifacts, build every
module with warnings treated as errors, and verify the axiom footprint of
the results listed in \code{Axioms.lean}, including the principal
comparisons:
\begin{verbatim}
lake exe cache get
lake build --wfail
lake env lean Axioms.lean > axioms.txt
python3 check_axioms.py axioms.txt
\end{verbatim}
The check accepts only the three foundational axioms of Lean
(\code{propext}, \code{Classical.choice} and \code{Quot.sound}) and fails
if any required public theorem is missing from the report. The archived sources are those of revision
\href{https://github.com/agalatan/grothendieck-lean/tree/\leanrevision/janson-chaos}{\texttt{\leanrevisionshort}}
of the project repository.

\section*{Acknowledgments}
The argument, its Lean formalization and this article were developed
with extensive use of AI systems: OpenAI's Codex, Anthropic's Claude
and Google's Gemini. The author is responsible for the content. The
development and review history is public in the repository cited in
Appendix~\ref{app:lean}. An earlier version of the formalization was
built on a port of parts of Michael R.~Douglas's
\href{https://github.com/mrdouglasny/gaussian-hilbert}{Gaussian Hilbert
space library}; the author thanks him for it.

\end{document}